\documentclass[12pt,a4paper]{amsart}
\usepackage[utf8]{inputenc}
\IfFileExists{lmodern.sty}{\usepackage[T1]{fontenc}\usepackage{lmodern}}{}
\usepackage{amsmath,amssymb,amsthm,mathtools}
\usepackage[a4paper,margin=26mm]{geometry}
\usepackage{microtype}
\usepackage{booktabs}
\usepackage[shortlabels]{enumitem}
\usepackage[hidelinks]{hyperref}
\theoremstyle{plain}
\newtheorem{theorem}{Theorem}[section]
\newtheorem{proposition}[theorem]{Proposition}
\newtheorem{lemma}[theorem]{Lemma}
\newtheorem{corollary}[theorem]{Corollary}
\theoremstyle{definition}
\newtheorem{definition}[theorem]{Definition}
\newtheorem{example}[theorem]{Example}
\theoremstyle{remark}
\newtheorem{remark}[theorem]{Remark}

\newcommand{\Soc}{\operatorname{Soc}}
\newcommand{\Ann}{\operatorname{Ann}}
\newcommand{\Nil}{\operatorname{Nil}}
\newcommand{\Hom}{\operatorname{Hom}}
\newcommand{\rad}{\operatorname{rad}}
\newcommand{\SC}{\mathcal{SC}}
\newcommand{\J}{\operatorname{J}}
\newcommand{\m}{\mathfrak m}
\newcommand{\Z}{\mathbb Z}
\newcommand{\F}{\mathbb F}
\newcommand{\qbinom}[2]{\genfrac{[}{]}{0pt}{}{#1}{#2}}

\begin{document}

\title{On SC-ideals of Commutative Rings}

\author{Omar H. Taha}
\address{General Directorate of Salah al-Din Education, Ministry of Education, Tikrit, Salah al-Din, 34001, Iraq}
\email{omar.h.tahamm2314@st.tu.edu.iq}

\subjclass[2020]{Primary 13C05. Secondary 13A15, 16D10}
\keywords{SC-ideal; socle; semisimple ideal; local ring; idealization; amalgamation}

\begin{abstract}
Let $W$ be a commutative ring with identity. A proper ideal $V$ is an SC-ideal if $ab\in V$ implies $a\in V$ or $ab\in\Soc(W)$. Taking $a=1$ shows that this condition is equivalent to $V\subseteq\Soc(W)$. Thus SC-ideals are precisely the proper semisimple ideals of $W$. We use this characterization to study their basic properties and their relation to $r$-ideals, $n$-ideals, prime ideals, $2$-absorbing ideals and soc-ideals. For a local ring that is not a field, the SC-ideals are exactly the vector subspaces of its socle, and each has square zero. We characterize the rings whose proper ideals are all SC-ideals and obtain counting formulas for finite rings and for $\Z_n$. For an idealization $W\ltimes S$, we describe all SC-ideals by triples $(I,A,\varphi)$ and give a criterion for every SC-ideal to split into its coordinates. For an amalgamation along a proper regular ideal, every SC-ideal splits, and no SC-ideal contains the kernel of the projection onto $W$.
\end{abstract}

\maketitle

\section{Introduction}\label{sec:intro}
Throughout the paper, rings are commutative with $1\neq0$, ring homomorphisms preserve identity, and modules are unital. A proper ideal $P$ of a ring $W$ is prime if
$ab\in P\quad\text{implies}\quad a\in P\ \text{or}\ b\in P$.\text{implies}
Several related classes of ideals arise by changing the condition on one factor. Mohamadian~\cite{mohamadian2015} introduced \emph{$r$-ideals}: a proper ideal $V$ is an $r$-ideal if
$ab\in V,\quad b\notin Z(W)\quad\text{implies}\quad a\in V$.
Here $Z(W)$ is the set of zero-divisors, including $0$. Tekir, Ko\c{c} and Oral~\cite{tekir2017} defined \emph{$n$-ideals} by replacing $Z(W)$ with the nilradical $\Nil(W)$. Badawi~\cite{badawi2007} studied \emph{$2$-absorbing ideals}, for which
$abc\in V\quad\text{implies}\quad ab\in V\ \text{or}\ ac\in V\ \text{or}\ bc\in V$.

The socle provides another way to modify the prime ideal condition. Recall that $\Soc(W)$ is the sum of the minimal ideals of $W$. Taha, El Najjar and Abdullah~\cite{taha2026} defined a proper ideal $V$ to be a \emph{soc-ideal} if
$ab\in V\quad\text{implies}\quad a\in V\ \text{or}\ b\in\Soc(W)$.
They proved that every soc-ideal is an $r$-ideal and considered soc-ideals in idealizations and amalgamated rings.

In this paper, we place the socle condition on the product. We call a proper ideal $V$ an \emph{SC-ideal} if
$ab\in V\quad\text{implies}\quad a\in V\ \text{or}\ ab\in\Soc(W)$.
The choice $a=1$ gives the main observation:
$V$ is an SC-ideal$\quad\text{if and only if}\quad V\subseteq\Soc(W)$.
Equivalently, SC-ideals are the proper ideals that are semisimple as $W$-modules. Our results follow by applying this characterization to the socle of each ring under consideration.

Section~\ref{sec:basic} gives the basic properties and compares SC-ideals with the classes above. Section~\ref{sec:local} treats local rings and characterizes the rings whose proper ideals are all SC-ideals. Section~\ref{sec:count} gives counting formulas for finite rings and for $\Z_n$. In Section~\ref{sec:idealization}, we describe SC-ideals of $W\ltimes S$ by triples $(I,A,\varphi)$; the homomorphism $\varphi$ records whether an ideal splits into its coordinates. Section~\ref{sec:amalgamation} shows that every SC-ideal splits in an amalgamation along a regular ideal. It also explains why an ideal induced from the first ring cannot be an SC-ideal under this hypothesis.

We use the following notation. The Jacobson radical is denoted by $\J(W)$, and $c\in W$ is \emph{regular} if $c\notin Z(W)$. For a $W$-module $M$, let $\Soc_W(M)$ be the sum of its simple submodules and let $\Ann_W(M)$ be its annihilator. If $M$ has no simple submodule, then $\Soc_W(M)=0$. A module is \emph{semisimple} if it is a direct sum of simple modules. For an ideal $A$ of $W$,
$\Soc_W(A)=A\cap\Soc(W)$,
since the simple submodules of $A$ are exactly the minimal ideals of $W$ contained in $A$. We refer to~\cite{anderson1992,atiyah1969} for the module and ring theory used below.
\section{SC-ideals and the socle}\label{sec:basic}

\begin{definition}
Let $V$ be a proper ideal of $W$. We call $V$ an \emph{SC-ideal} of $W$ if
\[
w_1,w_2\in W,\ w_1w_2\in V\ \text{implies}\ w_1\in V\ \text{ or }\ w_1w_2\in\Soc(W).
\]
The set of all SC-ideals of $W$ is denoted by $\SC(W)$.
\end{definition}

\begin{lemma}\cite{anderson1992} \label{F1}
Let $M$ be a semisimple $W$-module. Then $M$ is a direct sum of simple submodules. Moreover, every submodule $N$ of $M$ is a direct summand of $M$, and both $N$ and $M/N$ are semisimple.
\end{lemma}

\begin{proposition}\label{subsoc}
For a proper ideal $V$ of $W$, the following are equivalent:
\begin{enumerate}
\item $V\in\SC(W)$;
\item $V\subseteq\Soc(W)$;
\item $V$ is a semisimple $W$-module.
\end{enumerate}
\end{proposition}

\begin{proof}
$(1)\Rightarrow(2)$. For $v\in V$, properness gives $1\notin V$. Hence
$1\cdot v\in V\quad\text{implies}\quad v\in\Soc(W)$.

$(2)\Rightarrow(1)$. If $ab\in V\subseteq\Soc(W)$, the second alternative in the definition holds.

$(2)\Leftrightarrow(3)$. Every submodule of $\Soc(W)$ is semisimple by Lemma~\ref{F1}. Conversely, a semisimple ideal is a sum of minimal ideals of $W$, so it lies in $\Soc(W)$.
\end{proof}

We will use this characterization throughout. It first gives the following closure and annihilation properties.

\begin{proposition}\label{prop:basic}
Let $W$ be a ring.
\begin{enumerate}
\item If $V\in\SC(W)$ and $U\subseteq V$ is an ideal, then $U\in\SC(W)$. In particular $(0)\in\SC(W)$.
\item If $V_1,V_2\in\SC(W)$, then $V_1\cap V_2\in\SC(W)$, and $V_1+V_2\in\SC(W)$ whenever $V_1+V_2\neq W$.
\item If $\Soc(W)\neq W$, then $\Soc(W)$ is the largest SC-ideal, and
\[
\SC(W)=\{V:\ V\text{ is an ideal of }W\text{ and }V\subseteq\Soc(W)\}.
\]
\item $\J(W)\,V=0$ for every $V\in\SC(W)$. Consequently $\bigl(V\cap\J(W)\bigr)^2=0$.
\end{enumerate}
\end{proposition}

\begin{proof}
Parts (1)--(3) follow from Proposition~\ref{subsoc}, because subideals, intersections and sums of ideals contained in $\Soc(W)$ remain in $\Soc(W)$.

For (4), each minimal ideal $L$ has the form $L\cong W/\mathfrak n$ for a maximal ideal $\mathfrak n$. Thus $\J(W)L=0$, and
\[
\J(W)V\subseteq\J(W)\Soc(W)
=\J(W)\sum_L L=0.
\]
It follows that $(V\cap\J(W))^2\subseteq\J(W)V=0$.
\end{proof}

The next lemma explains why multiplication by a regular element can be cancelled inside a semisimple ideal.

\begin{lemma}\label{lem:key} \cite{anderson1992}
Let $c\in W$ be regular and let $y\in W$. If $cy\in\Soc(W)$, then $y\in Wcy$.
\end{lemma}

\begin{proposition}\label{prop:r}
Let $V\in\SC(W)$. Then:
\begin{enumerate}
\item $V$ is an $r$-ideal;
\item $V\subseteq Z(W)$, that is, $V$ contains no regular element.
\end{enumerate}
\end{proposition}

\begin{proof}
(1) If $ab\in V$ and $b$ is regular, Lemma~\ref{lem:key} gives
\[
ab\in V\subseteq\Soc(W)\quad\text{implies}\quad
a\in Wab\subseteq V.
\]
Thus $V$ is an $r$-ideal.

(2) If a regular element $c$ belonged to $V$, then (1), applied to $1\cdot c\in V$, would give $1\in V$. This contradicts $V\neq W$.
\end{proof}

\begin{corollary}\label{cor:regular}
Let $C$ be a ring and $A$ a proper ideal of $C$ that contains a regular element. Then $A$ is not semisimple; equivalently, $\Soc_C(A)\neq A$.
\end{corollary}

\begin{proof}
If $A$ were semisimple, Proposition~\ref{subsoc} would give $A\in\SC(C)$. Proposition~\ref{prop:r}(2) would then give $A\subseteq Z(C)$, contrary to the hypothesis.
\end{proof}

\begin{corollary}\label{cor5}
If $W$ is an integral domain, then $\SC(W)=\{(0)\}$.
\end{corollary}

\begin{proof}
For $V\in\SC(W)$, Proposition~\ref{prop:r}(2) gives
$V\subseteq Z(W)=\{0\}$.
The zero ideal is always an SC-ideal.
\end{proof}

\begin{example}\label{ex:Z4}
By Corollary~\ref{cor5}, the only SC-ideal of $\Z$ is $(0)$. In $\Z_4$, the only minimal ideal is $2\Z_4$, so $\Soc(\Z_4)=2\Z_4$ and $\SC(\Z_4)=\{(0),\,2\Z_4\}$.
\end{example}

\begin{proposition}\label{prop:soc}
Every soc-ideal of $W$ is an SC-ideal.
\end{proposition}

\begin{proof}
For $v\in V$, the soc-ideal condition applied to $1\cdot v\in V$ gives $v\in\Soc(W)$, since $1\notin V$. Thus $V\subseteq\Soc(W)$, and Proposition~\ref{subsoc} applies.
\end{proof}

\begin{example}\label{ex:cubic}
Let $W=K[x]/(x^3)$, where $K$ is a field, and put $\m=(\bar x)$. Elements outside $\m$ are units, while elements of $\m$ are nilpotent. Thus
$Z(W)=\Nil(W)=\m$.
For every ideal $V$, if $ab\in V$ and $b\notin\m$, then $a=(ab)b^{-1}\in V$. Hence every proper ideal is both an $r$-ideal and an $n$-ideal. However,
$\Soc(W)=(\bar x^2)\subsetneq\m$,
so $\m$ is not an SC-ideal.
\end{example}

\begin{example}\label{ex:z6}
For $W=\Z_6\cong\Z_2\times\Z_3$, we have $\Soc(W)=W$. Every proper ideal is therefore an SC-ideal. Nevertheless, $V=(\bar2)$ is not an $n$-ideal, since
\[
\bar1\cdot\bar2\in V,\qquad\bar2\notin\Nil(W)=0,\qquad\bar1\notin V.
\]
Also, $(0)$ is not prime because $\bar2\bar3=\bar0$ while both factors are nonzero. Conversely, $2\Z$ is prime in $\Z$ but is not an SC-ideal by Corollary~\ref{cor5}.
\end{example}

\begin{example}\label{ex:absorbing}
Let $W=K_1\times K_2\times K_3$, where the $K_i$ are fields. The zero ideal is an SC-ideal. Take
\[
a=(1,1,0),\qquad b=(1,0,1),\qquad c=(0,1,1).
\]
Then
\[
abc=0,\qquad ab=(1,0,0),\qquad ac=(0,1,0),\qquad bc=(0,0,1).
\]
Thus $(0)$ is not $2$-absorbing. Conversely, $6\Z$ is $2$-absorbing: if $6\mid abc$, choose a factor divisible by $2$ and one divisible by $3$. If they are distinct, their product is divisible by $6$; if they coincide, that factor times either of the others is divisible by $6$. Yet $6\Z$ is not an SC-ideal by Corollary~\ref{cor5}.
\end{example}

\begin{example}\label{ex:z63}
In $W=\Z_{63}\cong\Z_9\times\Z_7$, the minimal ideals are $(\overline{21})$ and $(\bar9)$, of orders $3$ and $7$, respectively. Hence
\[
\Soc(W)=(\overline{21})+(\bar9)=(\bar3).
\]
The ideal $V=(\overline{21})$ is an SC-ideal but is not a soc-ideal, because
\[
\bar3\bar7=\overline{21}\in V,\qquad\bar3\notin V,
\qquad\bar7\notin\Soc(W).
\]
\end{example}

\section{Local rings}\label{sec:local}

The results in this section hold for arbitrary local rings; no Artinian hypothesis is required.

\begin{lemma}\label{pr25}
Let $(W,\m)$ be a local ring. Then $\Soc(W)=\Ann_W(\m)$. If $W$ is not a field, then $\Soc(W)\subseteq\m$.
\end{lemma}

\begin{proof}
Since $\m=\J(W)$, we have $\m\Soc(W)=0$. Hence $\Soc(W)\subseteq\Ann_W(\m)$.

Conversely, let $0\neq w\in\Ann_W(\m)$. Maximality of $\m$ gives
\[
\m\subseteq\Ann_W(w)\subsetneq W
\quad\text{implies}\quad
\Ann_W(w)=\m.
\]
Therefore $Ww\cong W/\m$ is simple, so $w\in\Soc(W)$.

If $\Ann_W(\m)$ contains a unit $u$, then $u\m=0$ implies $\m=0$. Thus, when $W$ is not a field, $\Soc(W)\subseteq\m$.
\end{proof}

\begin{theorem}\label{thm:local}
Let $(W,\m)$ be a local ring which is not a field, and let $K=W/\m$. Then:
\begin{enumerate}
\item $\Soc(W)$ is a $K$-vector space, and $\SC(W)$ is exactly the set of $K$-subspaces of $\Soc(W)$;
\item $V^2=0$ for every $V\in\SC(W)$.
\end{enumerate}
\end{theorem}

\begin{proof}
(1) By Lemma~\ref{pr25}, $\m\Soc(W)=0$. The rule
\[
(w+\m)s=ws\qquad(w\in W,\ s\in\Soc(W))
\]
makes $\Soc(W)$ a $K$-vector space. Its $W$-submodules are exactly its $K$-subspaces. Each lies in $\Soc(W)\subseteq\m$, so each is proper. Now apply Proposition~\ref{subsoc}.

(2) For $V\in\SC(W)$,
\[
V^2\subseteq\m\Soc(W)=0.
\]
\end{proof}

\begin{corollary}\label{cor:simple}
Let $(W,\m)$ be local, not a field, with $\Soc(W)$ simple. Then $\SC(W)=\{(0),\Soc(W)\}$. In particular, for a field $K$ and $n\geq2$,
\[
\SC\bigl(K[x]/(x^n)\bigr)=\bigl\{(0),\ (\bar x^{\,n-1})\bigr\}.
\]
\end{corollary}

\begin{proof}
A simple $W$-module annihilated by $\m$ is one-dimensional over $K=W/\m$. It therefore has only the subspaces $0$ and itself. For $W=K[x]/(x^n)$,
\[
\Soc(W)=\Ann_W(\bar x)
=(\bar x^{\,n-1})=K\bar x^{\,n-1}.
\]
The conclusion follows from Theorem~\ref{thm:local}.
\end{proof}

\begin{example}\label{ex:five}
Let $W=\F_2[x,y]/(x,y)^2$ and $\m=(\bar x,\bar y)$. Since $\m^2=0$ and $W$ is not a field,
\[
\Soc(W)=\Ann_W(\m)=\m\cong\F_2^2.
\]
Its subspaces give the five SC-ideals
\[
(0),\qquad(\bar x),\qquad(\bar y),\qquad(\bar x+\bar y),\qquad(\bar x,\bar y).
\]
Each has square zero.
\end{example}

\begin{theorem}\label{thm:all}
Every proper ideal of $W$ is an SC-ideal if and only if
\begin{enumerate}
\item $W$ is a finite direct product of fields, or
\item $W$ is a local ring, not a field, with maximal ideal $\m$ satisfying $\m^2=0$.
\end{enumerate}
\end{theorem}

\begin{proof}
Suppose every proper ideal is an SC-ideal. If $\Soc(W)=W$, then $W$ is a cyclic semisimple module, so
\[
W=L_1\oplus\cdots\oplus L_k
\]
for finitely many minimal ideals $L_i$. Write $1=e_1+\cdots+e_k$ with $e_i\in L_i$. For $i\neq j$,
\[
L_iL_j\subseteq L_i\cap L_j=0.
\]
Consequently $e_i^2=e_i$, $L_i=e_iW$, and each $L_i$ is a field with identity $e_i$. Hence $W\cong\prod_{i=1}^kL_i$.

Now suppose $\Soc(W)\neq W$. For every nonunit $w$, the ideal $Ww$ is proper, so
\[
w\in Ww\subseteq\Soc(W).
\]
Conversely, a proper ideal contains no unit. Therefore the set of nonunits is exactly $\Soc(W)$. It is an ideal, so $W$ is local with maximal ideal $\m=\Soc(W)$. The ring is not a field, and Lemma~\ref{pr25} gives
\[
\m^2=\m\Soc(W)=0.
\]

Conversely, a finite product of fields satisfies $\Soc(W)=W$. If $W$ is local and $\m^2=0$, then every proper ideal $V$ satisfies
\[
V\subseteq\m\subseteq\Ann_W(\m)=\Soc(W).
\]
In either case, Proposition~\ref{subsoc} shows that every proper ideal is an SC-ideal.
\end{proof}

\section{Finite products and counting}\label{sec:count}

\begin{proposition}\label{prop:product}
Let $W=W_1\times\cdots\times W_s$ with nonzero rings $W_i$. Then
\[
\Soc(W)=\Soc(W_1)\times\cdots\times\Soc(W_s).
\]
Consequently, a proper ideal $V=V_1\times\cdots\times V_s$ of $W$ is an SC-ideal if and only if $V_i\subseteq\Soc(W_i)$ for every $i$. (The $V_i$ need not all be proper.)
\end{proposition}

\begin{proof}
Let $e_i$ be the $i$th coordinate idempotent. Every ideal $V$ splits as $V=\prod_i\pi_i(V)$. If $L$ is minimal, then
\[
L=\bigoplus_{i=1}^s e_iL,
\]
so exactly one summand is nonzero. That summand is a minimal ideal of the corresponding $W_i$. Conversely, every minimal ideal of $W_i$, placed in its coordinate, is minimal in $W$. Summing gives the socle formula. The criterion for $V$ follows from Proposition~\ref{subsoc}.
\end{proof}

For a prime power $q$ and integers $0\leq j\leq t$, the Gaussian binomial coefficient
\[
\qbinom{t}{j}_q=\prod_{h=0}^{j-1}\frac{q^{t-h}-1}{q^{j-h}-1},\qquad \qbinom{t}{0}_q=1,
\]
counts the $j$-dimensional subspaces of $\F_q^{\,t}$. Indeed, dividing the number of ordered independent $j$-tuples by the number of ordered bases of one such subspace gives
\[
\frac{\prod_{h=0}^{j-1}(q^t-q^h)}{\prod_{h=0}^{j-1}(q^j-q^h)}
=\qbinom{t}{j}_q.
\]
We write
\[
G_q(t)=\sum_{j=0}^{t}\qbinom{t}{j}_q=\text{total number of subspaces of }\F_q^{\,t}.
\]
For instance, $G_q(0)=1$, $G_q(1)=2$ and $G_q(2)=q+3$.

\begin{corollary}\label{cor:localcount}
Let $(W,\m)$ be local and not a field. If $|W/\m|=q$ and $\dim_{W/\m}\Soc(W)=t<\infty$, then $|\SC(W)|=G_q(t)$.
\end{corollary}

\begin{proof}
By Theorem~\ref{thm:local}, SC-ideals correspond exactly to the subspaces of the $t$-dimensional $\F_q$-space $\Soc(W)$. There are $G_q(t)$ such subspaces.
\end{proof}

\begin{theorem}\label{thm:finitecount}
Let $W$ be a finite ring, and write $W\cong W_1\times\cdots\times W_s$ with $(W_i,\m_i)$ local. Put $q_i=|W_i/\m_i|$ and $t_i=\dim_{W_i/\m_i}\Soc(W_i)$. Then
\[
|\SC(W)|=\prod_{i=1}^{s}G_{q_i}(t_i)\;-\;\delta,\qquad
\delta=\begin{cases}1,&\text{if every }W_i\text{ is a field},\\0,&\text{otherwise.}\end{cases}
\]
\end{theorem}

\begin{proof}
A finite commutative ring is a finite product of local rings~\cite{atiyah1969}. In the $i$th factor, $\m_i\Soc(W_i)=0$, so the ideals contained in $\Soc(W_i)$ are its residue-field subspaces. Their number is $G_{q_i}(t_i)$, including the two choices $0,W_i$ when $W_i$ is a field.

Proposition~\ref{prop:product} therefore gives
\[
\#\{V\trianglelefteq W:V\subseteq\Soc(W)\}
=\prod_{i=1}^sG_{q_i}(t_i).
\]
The only possible improper ideal in this count is $W$. It occurs precisely when $\Soc(W)=W$, equivalently when all the factors are fields. Subtracting this one choice proves the formula.
\end{proof}

\begin{theorem}\label{thm:zn}
Let $n\geq2$, $n=p_1^{\alpha_1}\cdots p_s^{\alpha_s}$ with distinct primes $p_i$ and $\alpha_i\geq1$, and let $\rad(n)=p_1\cdots p_s$. Then
\[
\Soc(\Z_n)=\Bigl(\overline{n/\rad(n)}\Bigr).
\]
Recall that every ideal of $\Z_n$ is $(\bar d)$ for a unique positive divisor $d$ of $n$. For $d\mid n$ with $d\neq1$,
\[
(\bar d)\in\SC(\Z_n)\iff \frac{n}{\rad(n)}\ \Big|\ d .
\]
Consequently,
\[
|\SC(\Z_n)|=\begin{cases}2^s-1,&\text{if } n \text{ is square-free},\\[2pt] 2^s,&\text{otherwise}.\end{cases}
\]
\end{theorem}

\begin{proof}
The Chinese remainder theorem and Lemma~\ref{pr25} give
\[
\Z_n\cong\prod_{i=1}^s\Z_{p_i^{\alpha_i}},
\qquad
\Soc(\Z_{p_i^{\alpha_i}})
=\Ann(\bar p_i)
=\bigl(\overline{p_i^{\alpha_i-1}}\bigr).
\]
By Proposition~\ref{prop:product}, these socles correspond to
\[
\Soc(\Z_n)=\Bigl(\overline{\prod_i p_i^{\alpha_i-1}}\Bigr)
=\Bigl(\overline{n/\rad(n)}\Bigr).
\]
For divisors $d,e$ of $n$, $(\bar d)\subseteq(\bar e)$ if and only if $e\mid d$. Thus, for $d\neq1$,
\[
(\bar d)\in\SC(\Z_n)
\quad\text{if and only if}\quad
\frac{n}{\rad(n)}\mid d.
\]
Write $d=\prod_i p_i^{\beta_i}$. The divisibility condition is equivalent to
\[
\beta_i\in\{\alpha_i-1,\alpha_i\}\qquad(1\leq i\leq s),
\]
so there are $2^s$ choices. The choice $d=1$ occurs exactly when $n$ is square-free and must be excluded. The choice $d=n$ represents $(0)$ and is included.
\end{proof}

\begin{example}
For $n=63=3^2\cdot7$ we get $n/\rad(n)=3$, and the four SC-ideals are
\[
(0),\qquad(\overline{21}),\qquad(\bar9),\qquad(\bar3).
\]
For $n=6$ we get the three SC-ideals $(0)$, $(\bar2)$, $(\bar3)$. Both agree with Theorem~\ref{thm:finitecount}: $2\cdot2-0=4$ and $2\cdot2-1=3$.
\end{example}

\section{SC-ideals in idealizations}\label{sec:idealization}

Let $S$ be a $W$-module. The idealization $T=W\ltimes S$ is the group $W\oplus S$ with
\[
(w_1,s_1)(w_2,s_2)=(w_1w_2,\ w_1s_2+w_2s_1),\qquad 1_T=(1,0).
\]
For an ideal $I$ of $W$ and a submodule $A$ of $S$ with $IS\subseteq A$, the set $I\ltimes A=I\oplus A$ is an ideal of $T$. We call such ideals \emph{homogeneous}: they split into their two coordinates. An ideal of $T$ need not have this form. Throughout this section we put
\[
B=\Soc(W)\cap\Ann_W(S),\qquad D=\Soc_W(S),\qquad N=0\ltimes S .
\]
Both $B$ and $D$ are semisimple $W$-modules. The ideal $N$ satisfies $N^2=0$ and $T/N\cong W$.

\begin{lemma}\label{49}
$\Soc(W\ltimes S)=B\ltimes D$. Moreover, if $m_W(S)$ denotes the set of minimal ideals of $W$ that annihilate $S$, then $B=\sum_{\mathfrak j\in m_W(S)}\mathfrak j$, so
\[
\Soc(W\ltimes S)=\Bigl(\sum_{\mathfrak j\in m_W(S)}\mathfrak j\Bigr)\ltimes\Soc_W(S).
\]
\end{lemma}

\begin{proof}
Since $N^2=0$, every simple $T$-module $L$ satisfies $NL=0$: otherwise $NL=L$, whence
\[
L=NL=N(NL)=N^2L=0,
\]
a contradiction. Thus $\Soc(T)\subseteq\Ann_T(N)$, where
\[
\Ann_T(N)=\Ann_W(S)\oplus S.
\]
On this annihilator, the $T$-action factors through $T/N\cong W$ and is the diagonal $W$-action. Its $T$-submodules are therefore its $W$-submodules. Every simple ideal of $T$ lies here, so
\begin{align*}
\Soc(T)
&=\Soc_W\bigl(\Ann_W(S)\oplus S\bigr)\\
&=\bigl(\Ann_W(S)\cap\Soc(W)\bigr)\oplus\Soc_W(S)\\
&=B\ltimes D.
\end{align*}
Finally, $B$ is semisimple. Its simple submodules are precisely the minimal ideals of $W$ that annihilate $S$, which proves the stated formula for $B$.
\end{proof}

\begin{corollary}\label{50}
A proper homogeneous ideal $I\ltimes A$ of $W\ltimes S$ is an SC-ideal if and only if $I\subseteq B$ and $A\subseteq D$.
\end{corollary}

\begin{proof}
By Proposition~\ref{subsoc} and Lemma~\ref{49},
\[
I\ltimes A\in\SC(T)
\quad\text{if and only if}\quad
I\ltimes A\subseteq B\ltimes D
\quad\text{if and only if}\quad I\subseteq B,\ A\subseteq D.
\]
\end{proof}

To describe SC-ideals that do not split, we use a homomorphism from a submodule of $B$ to a quotient of $D$.

\begin{theorem}\label{thm:graphs}
Let $T=W\ltimes S$. For a $W$-submodule $I\subseteq B$, a $W$-submodule $A\subseteq D$ and $\varphi\in\Hom_W(I,D/A)$, put
\[
V(I,A,\varphi)=\{(i,s)\in I\times D:\ s+A=\varphi(i)\}.
\]
Then:
\begin{enumerate}
\item $\SC(T)$ is exactly the set of proper subsets of $T$ of the form $V(I,A,\varphi)$;
\item the triple $(I,A,\varphi)$ is uniquely determined by $V=V(I,A,\varphi)$, namely
\[
I=\pi_1(V),\qquad A=\{s:(0,s)\in V\},\qquad \varphi(i)=s+A\ \text{ whenever } (i,s)\in V;
\]
\item $V(I,A,\varphi)$ is homogeneous if and only if $\varphi=0$, and then $V(I,A,0)=I\ltimes A$.
\end{enumerate}
\end{theorem}

\begin{proof}
Let $V\in\SC(T)$. Then $V\subseteq B\ltimes D$. Define
\[
I=\pi_1(V),\qquad A=\{s\in D:(0,s)\in V\}.
\]
For $i\in I$, choose $(i,s)\in V$ and set $\varphi(i)=s+A$. This is well defined because
\[
(i,s),(i,s')\in V\quad\text{implies}\quad
(0,s-s')\in V\quad\text{implies}\quad s-s'\in A.
\]
Addition and multiplication by $(w,0)$ show that $\varphi$ is $W$-linear. The definition gives $V=V(I,A,\varphi)$ and also proves the uniqueness in (2).

Conversely, let $V=V(I,A,\varphi)$. Linearity of $\varphi$ makes $V$ a $W$-submodule of $B\oplus D$. For $(w,u)\in T$ and $(i,s)\in V$, we have $iu=0$ and
\[
(w,u)(i,s)=(wi,ws),\qquad
ws+A=w\varphi(i)=\varphi(wi).
\]
Hence $V$ is an ideal contained in $\Soc(T)$, and it is an SC-ideal whenever it is proper. This proves (1).

For (3),
\[
\varphi=0\quad\text{implies}\quad V(I,A,\varphi)=I\ltimes A.
\]
If $V$ is homogeneous, its two components must be the $I$ and $A$ recovered above. Thus $(i,0)\in V$ for every $i\in I$, giving $\varphi(i)=0$.
\end{proof}

\begin{theorem}\label{thm:homogeneous}
The following are equivalent:
\begin{enumerate}
\item every SC-ideal of $W\ltimes S$ is homogeneous;
\item $\Hom_W(B,D)=0$;
\item no simple submodule of $B$ is isomorphic to a simple submodule of $D$.
\end{enumerate}
\end{theorem}

\begin{proof}
$(2)\Leftrightarrow(3)$. A nonzero map $B\to D$ is nonzero on some simple summand of $B$, and its restriction embeds that summand into $D$. Conversely, an isomorphism between simple submodules of $B$ and $D$ extends to a nonzero map $B\to D$, since every submodule of $B$ is a direct summand.

$(2)\Rightarrow(1)$. Let $V=V(I,A,\varphi)\in\SC(T)$. Semisimplicity gives splittings
\[
B=I\oplus I',\qquad D=A\oplus A'.
\]
Let $p:B\to I$ be the projection and $\iota:D/A\to D$ the embedding obtained from $D/A\cong A'$. Then
\[
\iota\varphi p\in\Hom_W(B,D)=0.
\]
Since $p$ is onto and $\iota$ is injective, $\varphi=0$. Theorem~\ref{thm:graphs} shows that $V$ is homogeneous.

$(1)\Rightarrow(2)$. If $0\neq f\in\Hom_W(B,D)$, its graph
\[
V(B,0,f)=\{(b,f(b)):b\in B\}
\]
is an ideal contained in $\Soc(T)$. Choose $b$ with $f(b)\neq0$. Then $(b,0)\notin V(B,0,f)$, so this ideal is proper. It is an SC-ideal with a nonzero graph map, contradicting (1).
\end{proof}

\begin{example}\label{ex:mixed}
Let $W=K[\varepsilon]/(\varepsilon^2)$ and $S=K$, with $W$ acting on $S$ through $W/(\bar\varepsilon)\cong K$. Then
\[
B=\Soc(W)\cap\Ann_W(S)=K\bar\varepsilon,
\qquad D=\Soc_W(S)=K.
\]
These modules are isomorphic and simple. For each $0\neq\lambda\in K$, the map $a\bar\varepsilon\mapsto\lambda a$ gives the SC-ideal
\[
V_\lambda=\{(a\bar\varepsilon,\lambda a):a\in K\}.
\]
Both coordinate projections are nonzero, but $V_\lambda$ meets each coordinate axis only in $0$. Thus $V_\lambda$ is not homogeneous. The ring itself has the description
\[
W\ltimes S\cong K[x,y]/(x,y)^2,
\]
under $(\bar\varepsilon,0)\mapsto\bar x$ and $(0,1)\mapsto\bar y$, since these generators and their product have square-zero relations.
\end{example}

\begin{example}\label{ex:nonartinian}
Let $S$ be a $K$-vector space with basis $e_1,e_2,\ldots$. In $T=K\ltimes S$, the maximal ideal $N=0\ltimes S$ satisfies $N^2=0$. Theorem~\ref{thm:all} shows that every proper ideal is an SC-ideal. Here Lemma~\ref{49} also gives $\Soc(T)=N$. However, $T$ is not Artinian: the ideals
\[
N_r=0\ltimes\operatorname{span}_K\{e_r,e_{r+1},\ldots\}
\qquad(r\geq1)
\]
form a strictly decreasing chain $N_1\supsetneq N_2\supsetneq\cdots$.
\end{example}

\section{SC-ideals in amalgamated rings}\label{sec:amalgamation}

In this section $W$ and $S$ are rings, $\rho\colon W\to S$ is a ring homomorphism, and $\mathfrak v$ is a proper ideal of $S$. The amalgamation of $W$ with $S$ along $\mathfrak v$ \cite{danna2009} is
\[
T=W\bowtie^\rho\mathfrak v=\{(w,\ \rho(w)+v):\ w\in W,\ v\in\mathfrak v\}\subseteq W\times S .
\]
Put $C=\rho(W)+\mathfrak v$, a subring of $S$. The two projections $T\to W$ and $T\to C$ are onto, so $W$ and $C$ (and hence $\mathfrak v$) are $T$-modules. Note that $0\times\mathfrak v\subseteq T$ and
\begin{equation}\label{eq:action}
\bigl(w,\ \rho(w)+v\bigr)\cdot(0,a)=\bigl(0,\ (\rho(w)+v)\,a\bigr),
\end{equation}
so $T$ acts on $0\times\mathfrak v$ exactly as $C$ acts on $\mathfrak v$.

We assume that \emph{$\mathfrak v$ is regular}, that is, $\mathfrak v$ contains some $c\notin Z(S)$; then $c$ is also regular in $C$. The symbols $B$ and $D$ now have a new meaning, parallel to Section~\ref{sec:idealization}: let $m_W(\rho,\mathfrak v)$ be the set of minimal ideals $\mathfrak j$ of $W$ with $\rho(\mathfrak j)\subseteq\mathfrak v$, and put
\[
B=\sum_{\mathfrak j\in m_W(\rho,\mathfrak v)}\mathfrak j,\qquad D=\Soc_C(\mathfrak v).
\]
The second socle is taken over $C$, not over $S$. Note that $\rho(B)\subseteq\mathfrak v$, so $B\times D\subseteq T$.

\begin{lemma}\label{51}
If $\mathfrak v$ is regular, then every minimal ideal of $T$ is either $\mathfrak j\times0$ with $\mathfrak j\in m_W(\rho,\mathfrak v)$, or $0\times A$ with $A$ a simple $C$-submodule of $\mathfrak v$. Consequently,
\[
\Soc(W\bowtie^\rho\mathfrak v)=B\times D .
\]
\end{lemma}

\begin{proof}
Choose a regular element $c\in\mathfrak v$, and let $L$ be a minimal ideal of $T$. If $\pi_1(L)=0$, then $L=0\times A$ for some $A\subseteq\mathfrak v$. Equation~\eqref{eq:action} shows that $A$ is a simple $C$-module.

If $\pi_1(L)\neq0$, simplicity gives $L\cap\ker\pi_1=0$. For $(w,s)\in L$,
\[
(0,c)(w,s)=(0,cs)\in L\cap\ker\pi_1=0.
\]
Since $c$ is regular, $s=0$. Thus $L=\mathfrak j\times0$, where $\mathfrak j$ is minimal in $W$. Membership in $T$ gives
\[
(j,0)\in T\quad\text{implies}\quad\rho(j)\in\mathfrak v, 
\qquad \text{so} \qquad \mathfrak j\in m_W(\rho,\mathfrak v)
\].

Conversely, $\mathfrak j\times0$ and $0\times A$ of the stated forms are minimal ideals: the actions factor through the surjections $T\to W$ and $T\to C$, respectively. Summing these ideals yields $\Soc(T)=B\times D$.
\end{proof}

\begin{proposition}\label{prop:amalgSC}
Let $\mathfrak v$ be regular and let $J$ be a proper ideal of $T=W\bowtie^\rho\mathfrak v$. Then
\[
J\in\SC(T)\quad\text{if and only if}\quad J\subseteq B\times D.
\]
Equivalently, $J=I\times A$ for an ideal $I$ of $W$ with $I\subseteq B$ and a $C$-submodule $A$ of $D$. In particular, every SC-ideal of $T$ is homogeneous.
\end{proposition}

\begin{proof}
Proposition~\ref{subsoc} and Lemma~\ref{51} give
\[
J\in\SC(T)\quad\text{if and only if}\quad J\subseteq B\times D.
\]
Such a $J$ is semisimple, hence a sum of minimal ideals of $T$. Lemma~\ref{51} places every one of those ideals on a coordinate axis. Collecting the two types gives $J=I\times A$, with $I\subseteq B$ and $A\subseteq D$.

Conversely, these conditions ensure $I\times A\subseteq T$, because $\rho(I)\subseteq\mathfrak v$. Moreover,
\[
(w,\rho(w)+v)(i,a)=\bigl(wi,(\rho(w)+v)a\bigr)\in I\times A.
\]
Thus $I\times A$ is an ideal contained in $B\times D$, proving the remaining implication.
\end{proof}

\begin{remark}\label{rem:compare}
The regular element $c\in\mathfrak v$ explains the splitting in Proposition~\ref{prop:amalgSC}. Indeed,
\[
(0,c)(b,0)=0,\qquad (0,c)(0,a)=(0,ca),
\]
and $ca\neq0$ whenever $a\neq0$. Thus $(0,c)$ annihilates $B\times0$ and acts injectively on $0\times D$. For a $T$-linear map $f:B\times0\to0\times D$,
\[
(0,c)f(b,0)=f\bigl((0,c)(b,0)\bigr)=0,
\]
so $f=0$. This is the counterpart of the vanishing condition in Theorem~\ref{thm:homogeneous}.
\end{remark}

\begin{theorem}\label{thm:noinduced}
Let $\mathfrak v$ be a proper regular ideal of $S$. Then no SC-ideal of $T=W\bowtie^\rho\mathfrak v$ contains $0\times\mathfrak v$. In particular, for every proper ideal $\mathfrak p$ of $W$, the ideal
\[
\mathfrak p\bowtie^\rho\mathfrak v=\{(p,\ \rho(p)+v):\ p\in\mathfrak p,\ v\in\mathfrak v\}
\]
is not an SC-ideal of $T$.
\end{theorem}

\begin{proof}
The ideal $\mathfrak v$ is proper in $C$ and contains a regular element of $C$. Corollary~\ref{cor:regular} therefore gives
\[
D=\Soc_C(\mathfrak v)\subsetneq\mathfrak v.
\]
If $J\in\SC(T)$ contained $0\times\mathfrak v$, then
\[
0\times\mathfrak v\subseteq J\subseteq B\times D
\quad\text{implies}\quad\mathfrak v\subseteq D,
\]
a contradiction. Every $\mathfrak p\bowtie^\rho\mathfrak v$ contains $0\times\mathfrak v$, so the last claim follows.
\end{proof}

\begin{example}\label{ex:regularneeded}
The regularity assumption in Theorem~\ref{thm:noinduced} is necessary. Let
\[
W=S=K[\varepsilon]/(\varepsilon^2),\qquad
\rho=\mathrm{id},\qquad
\mathfrak p=\mathfrak v=(\bar\varepsilon).
\]
The ideal $\mathfrak v$ contains no regular element. In $T=W\bowtie\mathfrak v$, put
\[
\mathfrak n=\mathfrak p\bowtie\mathfrak v
=(\bar\varepsilon)\times(\bar\varepsilon).
\]
Then $T/\mathfrak n\cong K$ and $\mathfrak n^2=0$. Every prime ideal contains $\mathfrak n$, since its elements are nilpotent, so $\mathfrak n$ is the unique maximal ideal. Hence $T$ is local, and Theorem~\ref{thm:all} gives
\[
\mathfrak p\bowtie\mathfrak v=\mathfrak n\in\SC(T).
\]
This induced ideal is therefore an SC-ideal when regularity is absent.
\end{example}

\end{document}